\documentclass[11pt]{amsart}
\usepackage{enumitem}
\usepackage{a4wide}
\usepackage{amsmath,amssymb,amsfonts,amsthm}
\IfFileExists{accents.sty}{\usepackage{accents}}{}
\usepackage{mathtools}
\mathtoolsset{showonlyrefs}
\usepackage{xcolor}

\usepackage{tikz}
\usetikzlibrary{decorations.pathreplacing}
\usepackage{cancel}

\usepackage[colorlinks=true,urlcolor=blue,
citecolor=red,linkcolor=blue,linktocpage,pdfpagelabels,
bookmarksnumbered,bookmarksopen]{hyperref}

\theoremstyle{plain}

\newtheorem{theorem}{Theorem}[section]
\newtheorem{lemma}[theorem]{Lemma}
\newtheorem{proposition}[theorem]{Proposition}

\newtheorem{remark}[theorem]{Remark}
\theoremstyle{definition}
\newtheorem{definition}[theorem]{Definition}
\theoremstyle{definition}
\numberwithin{equation}{section}

\def\Om{\Omega}
\def\R{\mathbb{R}}
\def\SSS{\mathbb{S}}

\def\N{\mathbb{N}}
\def\dist{\textup{dist}}
\def\H{\mathcal{H}}

\def\half{\frac{1}{2}}

\def\vphi{\varphi}
\def\C{\mathbf{C}}

\renewcommand{\div}{\mathrm{div}}

\def\eps{\varepsilon}
\def\H{\mathcal{H}}
\newcommand{\slg}{(D^2\Psi)^{-1}\nabla}

\renewcommand{\H}{\mathcal H}

\newcommand{\pa}{\partial}

\newcommand{\medint}{-\kern -,375cm\int}
\newcommand{\medintinrigo}{-\kern -,315cm\int}

\def\beq{\begin{equation}}
\def\eeq{\end{equation}}

\newcommand{\Wulff}{W_\Phi}
\newcommand{\Pphi}{P_\Phi}
\newcommand{\diver}{\operatorname{div}}

\newcommand{\mres}{\mathbin{\vrule height 1.6ex depth 0pt width
0.13ex\vrule height 0.13ex depth 0pt width 1.3ex}}

\title[Anisotropic capillarity outside convex sets]{The isoperimetric inequality for anisotropic capillarity outside convex sets}

\author{Giulia Anastasi}
\address{Dipartimento di Scienze Matematiche Fisiche e Informatiche, Universit\`a di Parma, Italy}\email{giulia.anastasi@unipr.it}

\author{Vesa Julin}
\address{Matematiikan ja Tilastotieteen Laitos, Jyv\"askyl\"an Yliopisto, Finland}\email{vesa.julin@jyu.fi}

\author{Massimiliano Morini}
\address{Dipartimento di Scienze Matematiche Fisiche e Informatiche, Universit\`a di Parma, Italy}\email{massimiliano.morini@unipr.it}

\begin{document}

\begin{abstract}
We consider an anisotropic capillary energy for sets of finite perimeter outside a closed convex set with nonempty interior. We prove a sharp isoperimetric inequality which states that, for any prescribed volume, the energy is bounded below by that of an optimally oriented truncated Wulff-shape supported on a hyperplane. This extends the isotropic inequality of \cite{FJMP2026} to the anisotropic setting. The method is based on a new variant of the ABP approach, where the affine supporting functions are replaced by functions adapted to the geometry of the convex set, and it provides a new and shorter proof of the inequality also in the isotropic case.
\end{abstract}

\maketitle

\section{Introduction}

Let $\C \subset \R^N$ be a closed convex set and $\lambda \in (-1,1)$.  For a set $E \subset \R^N \setminus \C$ of finite perimeter the \textit{anisotropic capillary energy} associated with an {\em arbitrary} norm $\Phi$ is defined as
\beq\label{cap-energy-def}
\mathbf{J}_{\lambda, \C}^\Phi(E) \coloneqq \Pphi(E; \R^N \setminus \C) - \lambda \int_{\partial^* E \cap \C} \Phi(\nu_E) \, d \mathcal{H}^{N-1}.
\eeq
 Here $\partial^*E$ stands for the reduced boundary of $E$, $\nu_E$ denotes the outer unit normal of $E$, and 
 \beq\label{anis-per}
\Pphi (E; \R^N \setminus \C) \coloneqq \int_{\pa^*E \cap (\R^N \setminus \C)} \Phi(\nu_E)\, d \H^{N-1}  
\eeq
is  the anisotropic perimeter of $E$ in $\R^N \setminus \C$ (see \cite{Maggi2012} for the precise definitions). 

The energy  \eqref{cap-energy-def}  models a droplet, represented by $E$, in contact with a solid substrate $\C$. It balances the anisotropic energy of the free surface against the interaction energy between the droplet and the substrate. The adhesion coefficient $\lambda$ determines the energetic preference for contact with the substrate. In the isotropic case $\Phi(x)= |x|$ it describes a liquid drop, and we refer to \cite{F1986} for an introduction to capillarity theory. Anisotropic surface energies arise instead in the description of crystalline materials, see \cite{H1951, T2012}. In this setting $E$ represents a small solid particle, and its equilibrium shape on a flat substrate is a truncated Wulff shape, also known as the Winterbottom shape, see \cite{W1967, KS2025}. We refer to \cite{DPM2015} for the regularity theory of anisotropic capillarity problems.

We study the minimization of \eqref{cap-energy-def} under a prescribed volume constraint. Let
\[
\Wulff \coloneqq \{ x \in \R^N \, :\, x \cdot n < \Phi(n) \text{ for every } n \in \SSS^{N-1}\}, 
\]
be the Wulff shape associated with $\Phi$. For $n\in \SSS^{N-1}$, define
\[
\mathbf{H}_{\lambda, n} \coloneqq \{ x \in \R^{N}:  x \cdot n \leq \lambda \Phi(n)\},
\]
and set 
 \begin{equation} \label{eq:optimal-truncation}
         \beta_{\lambda,\Phi} \coloneqq   \min_{n \in \SSS^{N-1}}  |\Wulff \setminus \mathbf{H}_{\lambda, n}|. 
 \end{equation}    
Our main result reads as follows. 
\begin{theorem}\label{cap-theo}
    Let $\lambda \in (-1,1)$ and let $\C$ be a closed convex set with non-empty interior. For every set of finite perimeter $E \subset \R^N \setminus \C$ with finite measure  it holds 
    \beq\label{isop-ineq}
     \mathbf{J}_{\lambda,\C}^\Phi (E) \geq N \beta_{\lambda,\Phi}^{1/N} |E|^{(N-1)/N}. 
    \eeq
    Moreover, if  $n_0 \in \SSS^{N-1}$ satisfies $|\Wulff \setminus \mathbf{H}_{\lambda, n_0}| = \beta_{\lambda,\Phi}$, the equality in \eqref{isop-ineq} holds for 
    \[
    \C = \mathbf{H}_{\lambda, n_0}\qquad \text{and} \qquad E = \Wulff \setminus \mathbf{H}_{\lambda, n_0},
    \]
    and for every simultaneous translation and dilation of this pair. 
    \end{theorem}
We notice that, when $\lambda = 0$, inequality  \eqref{isop-ineq} reduces to
\beq\label{isop-ineq-0lambda}
\Pphi(E; \R^N \setminus \C) \geq N \Big( \frac{|\Wulff|}{2}\Big)^{1/N} |E|^{(N-1)/N},
\eeq
 and the equality is attained by the half Wulff shape $\Wulff \setminus \mathbf{H}_{0, n}$ supported on the half-space $\mathbf{H}_{0, n}$, for every direction $n \in \SSS^{N-1}$.
\begin{figure}[ht]
\centering
\begin{tabular}{@{}c@{\hspace{0.012\textwidth}}c@{\hspace{0.012\textwidth}}c@{}}
\includegraphics[height=0.315\textwidth]{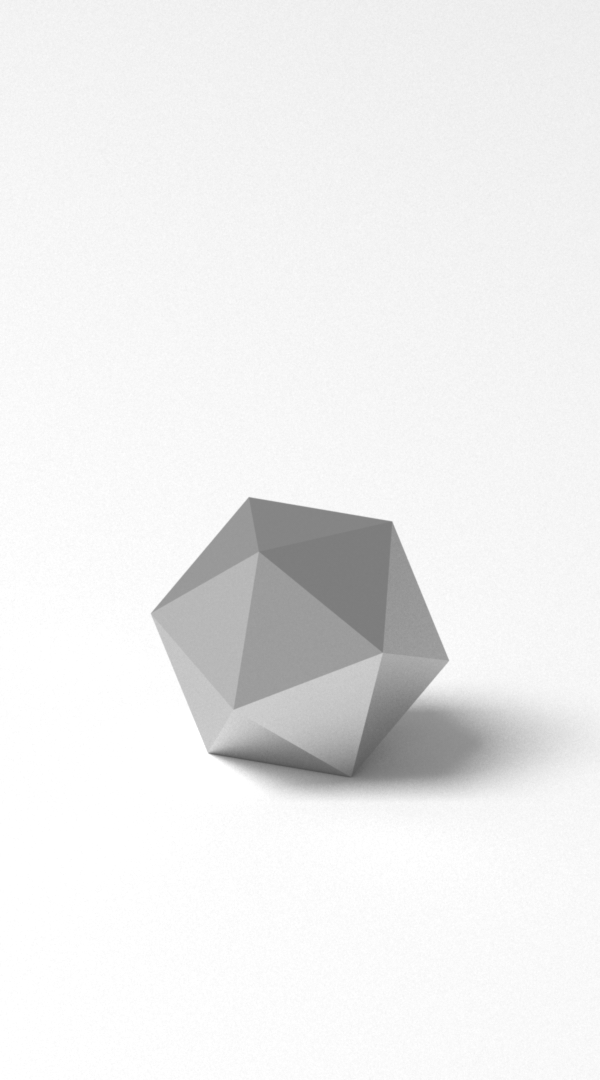} &
\includegraphics[height=0.315\textwidth]{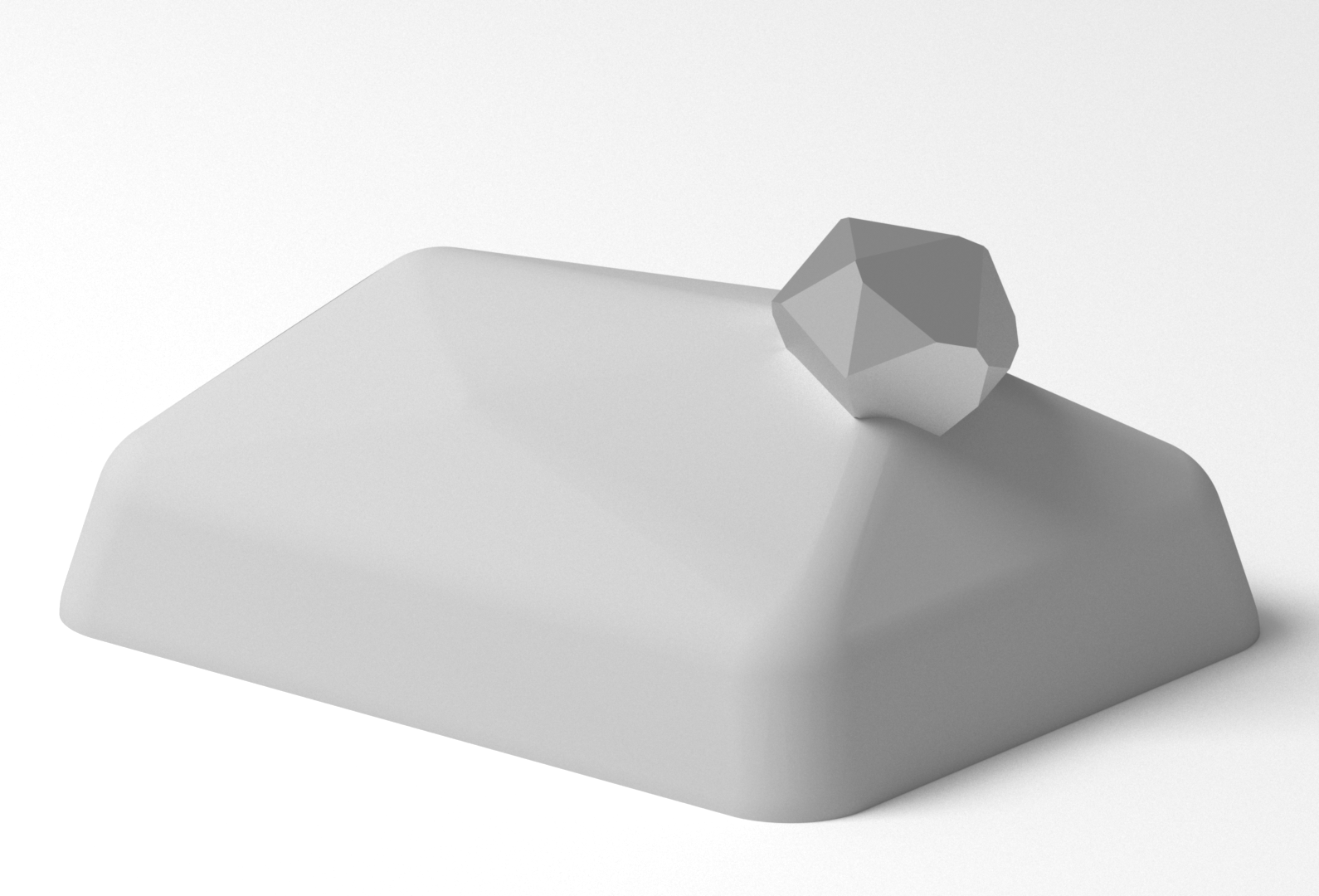} &
\includegraphics[height=0.315\textwidth]{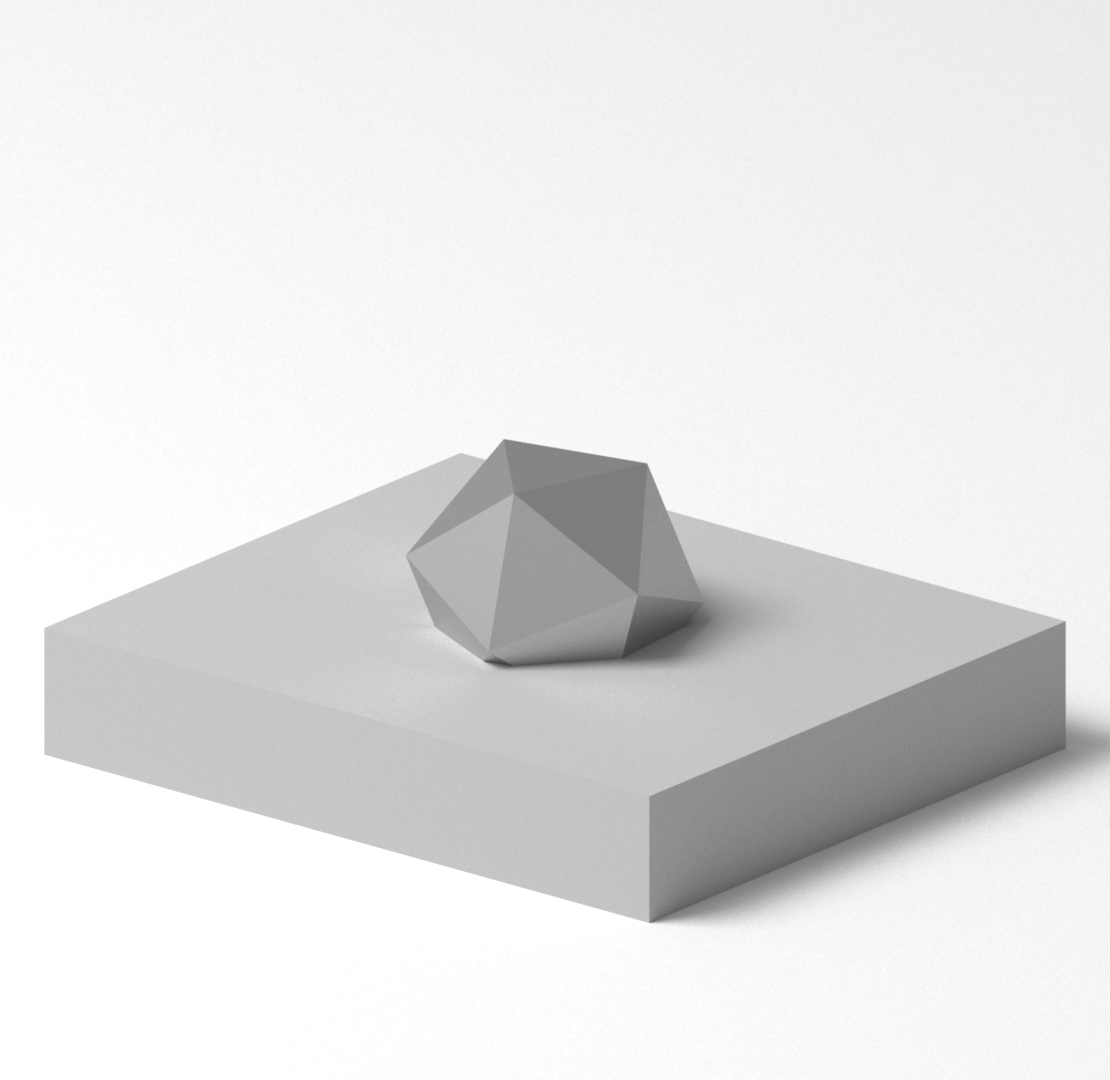} \\
(a) & (b) & (c)
\end{tabular}
\caption{(b) A crystalline droplet supported on a convex set.  (c) The optimal configuration of Theorem \ref{cap-theo} with the same volume as in (b), i.e., the truncated Wulff shape $W_\Phi \setminus \mathbf{H}_{\lambda, n_0}$ supported on the half-space $\mathbf{H}_{\lambda, n_0}$. Here $\lambda = -0.4$ and $\Phi$ is a crystalline norm, whose Wulff shape $W_\Phi$ is the regular icosahedron  (a).}
\label{fig:droplets}
\end{figure}

In the isotropic case  $\Phi(x)= |x|$ the inequality \eqref{isop-ineq}  was proved for $\lambda = 0$  in \cite{CGR2007} using the restricted normal cones introduced in \cite{CGR2006} (see also \cite{LWW2023} for an ABP reformulation of the same type of arguments), with the equality cases characterized in \cite{FM2023}. The general isotropic inequality for  $\lambda \in (-1,1)$ was settled in \cite{FJMP2026} using the ABP method. The latter work also provides the rigidity, i.e., the characterization of the minimizers as spherical caps sitting on a flat part of the boundary of $\C$. Theorem \ref{cap-theo} extends this inequality to the anisotropic setting. We do not address here the characterization of the equality cases. 

The anisotropic inequality was previously known when $\C$ is a half-space in \cite{KS2025}, for $\lambda=0$ and a Euclidean ball as the obstacle $\C = B_1$ in \cite{Tu2020}, and in the planar case for $\lambda \in (-1,0]$ and general convex obstacles  in \cite{CQZ2026}. For positive $\lambda$ and in  higher dimensions, the results  in \cite{CQZ2026} require additional geometric conditions on the wetted region, and the general case is left open there. Both \cite{Tu2020, CQZ2026} rely on the ABP method. 
To the best of our knowledge, Theorem~\ref{cap-theo} is the first result of this type which holds in every dimension, for all $\lambda \in (-1,1)$ and for every norm $\Phi$, without additional assumptions on $\C$.

The proof of Theorem \ref{cap-theo} is based on a new variant of the ABP method, which in the isotropic case $\Phi(x)= |x|$ yields a simpler and shorter proof of the inequality in \cite{FJMP2026}.
We now outline our argument and explain how it simplifies the approach of \cite{FJMP2026}. Let us assume that the set $E$ is smooth, in which case we denote $E = \Omega$. Denote also 
\[
\Sigma \coloneqq \pa \Omega \setminus \C \qquad \text{and} \qquad  \Gamma \coloneqq \pa \Omega \cap \C.
\]
We recall that the ABP method was originally introduced by Cabré in \cite{C2008} to solve the isoperimetric problem. In  \cite{FJMP2026} this method was further developed for capillary problems outside convex sets
by introducing the  Neumann boundary problem 
\begin{equation*}
    \begin{cases}
        \Delta u = c & \text{in } \Omega, \\ \pa_\nu u = 1 & \text{on } \Sigma, \\
         \pa_\nu u = -\lambda  & \text{on }  \Gamma,
    \end{cases}
\end{equation*}
where we set $c =\big(\H^{N-1}( \Sigma) - \lambda \H^{N-1}( \Gamma)\big)/|\Omega|$, while $\pa_\nu u$ denotes the  exterior normal derivative of $u$.  The crucial step is to prove that the lower contact set 
\[
\widehat{\Omega} \coloneqq \big{\{} x \in \Om \colon u(y) \geq u(x) + \nabla u(x) \cdot (y-x) \quad \text{for all } y \in \overline{\Om} \big{\}},
\]
 satisfies
\beq\label{Cabrè-incl-eq}
|\nabla u(\widehat{\Omega})| \geq |B_1 \cap \{ x_N > \lambda\}|.
\eeq
The proof of \eqref{Cabrè-incl-eq}   requires a delicate geometric argument, which exploits the symmetries of the Euclidean ball, namely its invariance under reflections and rotations, and the fact that the measure of $B_1 \cap \{ x \cdot n > \lambda\}$ does not depend on $n \in \SSS^{N-1}$. These properties fail for a general Wulff shape, and it is not clear how to adapt the argument to the anisotropic setting. The inequality in the isotropic case then follows from the area formula and the arithmetic–geometric mean inequality, see \cite{FJMP2026} for the precise argument.

Our key idea is to replace affine supporting functions with functions adapted to the geometry of the obstacle. To explain the construction, assume $\C$ is smooth and uniformly convex, the general case is obtained by approximation. Define 
\beq\label{Psi-def}
d(x) \coloneqq \dist (x, \C) - \dist (x, \R^N \setminus \C) , \hspace{6mm} \Psi (x)  \coloneqq d(x) + \half d(x)^2,
\eeq
then $\nabla \Psi(x) = \nu_{\C}(x)$ for $x \in \partial \C$.
The last identity suggests using 
\[
x \mapsto v \cdot \nabla \Psi (x) + a, 
\]
where $v \in \Wulff$ and $a \in \R$, as supporting functions in the ABP-argument. Notice that the quadratic term in \eqref{Psi-def}, together with the uniform convexity assumption on $\C$, ensures that $D^2 \Psi(x)$ is  positive definite and uniformly elliptic on bounded subsets of the exterior of $\C$. 

If $u-v\cdot \nabla \Psi$ attains an interior minimum at $x$, then $\nabla u(x) = D^2 \Psi(x) v$.
Thus, the slope $v$ can no longer be recovered directly from $\nabla u$, but rather from the adapted \textit{slope map} 
\beq\label{slope-map-def}
T \coloneqq (D^2\Psi)^{-1} \nabla u. 
\eeq
This leads us to consider the modified Neumann problem
\beq
\begin{cases}
    \operatorname{div}(\slg u) = c_{\Omega,\Phi} & \text{in } \Omega, \\  \slg u  \cdot \nu = \Phi(\nu) & \text{on } \Sigma, \\ \slg u \cdot \nu = -\lambda \Phi(\nu) & \text{on } \Gamma,
\end{cases}
\eeq
where $c_{\Omega,\Phi} = \mathbf{J}_{\lambda,\C}^\Phi(\Omega)/|\Omega|$.  The associated contact set is
\beq\label{supp-hyp-set-def}
\Omega^* \coloneqq \big{\{} x \in \Omega \, : \, T(x) \in \Wulff, u(y) - u(x) \geq T(x) \cdot (\nabla \Psi(y) - \nabla \Psi(x)) \text{ for every } y \in \overline{\Omega}\big{\}}. 
\eeq
Let  $x_0 \in \Gamma$ be a minimum point of $u - \lambda \Phi(\nu_\C)$ on $\Gamma$ and set $n_0 = \nu_\C(x_0)$. Lemma \ref{covering-lemma} establishes the inclusion
\[
W_\Phi \setminus  \mathbf{H}_{\lambda, n_0} \subset T(\Omega^*). 
\]
This inclusion is the key step in our proof, since it replaces the more delicate estimate \eqref{Cabrè-incl-eq}. Its proof is elementary. Indeed, let $v \in W_\Phi \setminus  \mathbf{H}_{\lambda, n_0}$ and assume that $u - v \cdot \nabla \Psi$ attains its minimum on $\overline{\Omega}$ at a point $x_v \in \Gamma$. Since $\nabla \Psi = \nu_\C$ on $\pa \C$, the minimality of $x_v$ and of $x_0$ yields
\[
v \cdot \nu_\C(x_v) \geq u(x_v) - u(x_0) + v \cdot \nu_\C(x_0) > \lambda \Phi(\nu_\C(x_v)),
\]
which is not compatible with the Neumann condition on $\Gamma$. Similarly, the minimum cannot be attained on $\Sigma$, since $v \in \Wulff$. Hence, it is attained at a point $x_v \in \Omega$ and $v = T(x_v)$, we refer to Lemma~\ref{covering-lemma} for the details.  The theorem then follows from an adapted ABP argument (see the inequalities in  \eqref{01-theo-eq}).

\section{Preliminary results}
In this section, we introduce the notation and establish some preliminary results that will be needed throughout the paper. 

As mentioned in the introduction, we begin by imposing a regularity condition on the sets. We denote $E=\Omega$ when the set is assumed to be regular. In particular, let 
\beq\label{C-hyp}
\C \subset \R^N \text{ be compact, uniformly convex of class } C^4 
\eeq
and let
\beq\label{E-hyp}
\begin{split}
\Omega \subset \R^N \setminus \C & \text{ be a bounded open Lipschitz set.  }\\ &\text{Denote further } \,\, \Sigma \coloneqq \pa \Omega \setminus \C \,\, \text{and} \,\, 
\Gamma \coloneqq \partial \Omega \cap \C   \text{ and assume } \\
&\overline \Sigma \,\, \text{and} \,\, \Gamma \,\, \text{are} \,\,(N-1) \text{-manifolds with boundary of class } C^4. 
\end{split}
\eeq 
 The boundary $\Sigma$ is usually referred to as the \textit{free boundary}, whereas $\Gamma$ is called the \textit{wetted region}. We denote by $\nu_\Omega$ and $\nu_\C$ the outer unit normals of $\pa \Omega$ and $\pa \C$, respectively. We also denote by $\nu_\Sigma = \nu_\Omega$ the outer unit normal on $\Sigma$, that, by assumption, admits a continuous extension to $\partial \Sigma$, that we will still denote by $\nu_\Sigma$. Moreover, we define $\nu_\Gamma = - \nu_\C$ on $\Gamma$.

We also set $\gamma \coloneqq \overline{\Sigma} \cap \C$, which is the boundary shared by $\Sigma$ and $\Gamma$, which we refer to as the \textit{contact set}. Note that the Lipschitz regularity of $\Omega$ yields $\nu_\Gamma \cdot \nu_\Sigma > -1$ on $\gamma$, but this does not imply regularity of $\gamma$. Therefore, in addition to \eqref{C-hyp} and \eqref{E-hyp}, we assume that $\gamma$ is an $(N-2)$-dimensional manifold of class $C^4$. This follows from the following regularity assumption,
\begin{equation}
    \label{g-hyp}
|\nu_\Gamma(x) \cdot \nu_\Sigma(x)| < 1 \qquad \text{for all } \, x \in \gamma.  
\end{equation}
In other words, the vectors $\nu_\Gamma(x)$ and $ \nu_\Sigma(x)$ are linearly independent.

Finally, let us recall the definition of Kuratowski and Hausdorff convergences. We say that a sequence of closed sets $C_n \subset \R^N$ converges in the sense of Kuratowski to a closed set $C\subset \R^N$, and we write $C_n \overset{\mathcal{K}}{\longrightarrow} C$, if the following conditions are satisfied: 
\begin{itemize}
    \item[(i)] if $x_n \in C_n$ for every $n$, then any cluster point of $x_n$ belongs to $C$; 
    \item[(ii)] any $x \in C$ is the limit of a sequence $x_n$ with $x_n \in C_n$ for every $n \in \N$. 
\end{itemize}
We say that $C_n$ converges to $C$ in the Hausdorff sense, and we write $C_n \overset{\mathcal{H}}{\longrightarrow}C$, if
\[
d_{\mathrm{H}}(C_n,C) \rightarrow 0,
\]
where $d_{\mathrm{H}}$ denotes the Hausdorff distance between $C_n$ and $C$.


\subsection{The Neumann problem}
Let $\Omega$ and $\C$ be connected and satisfy the conditions \eqref{C-hyp} and \eqref{E-hyp}, and let $\Psi$ be as defined in \eqref{Psi-def}. As mentioned above, we consider the Neumann problem 
\beq\label{Neumann-problem}
\begin{cases}
    \operatorname{div}(\slg u) = c_{\Omega,\Phi} & \text{in } \Omega, \\  \slg u  \cdot \nu_\Sigma = \Phi(\nu_\Sigma) & \text{on } \Sigma, \\ \slg u \cdot \nu_\Gamma = -\lambda \Phi(\nu_\Gamma) & \text{on } \Gamma,
\end{cases}
\eeq
where we set
\beq\label{constant-def}
c_{\Omega,\Phi}\coloneqq \frac{\Pphi(\Omega; \R^N \setminus \C) - \lambda \int_\Gamma \Phi (\nu_\Gamma) \, d \mathcal{H}^{N-1}}{|\Omega|}. 
\eeq
We say that $u \in H^1(\Omega)$ is a variational solution of \eqref{Neumann-problem} if it satisfies 
\beq\label{var-probl-eq}
\int_\Omega \slg u \cdot \nabla \vphi \, dx = - \int_\Omega c_{\Omega, \Phi} \vphi \, d x + \int_{\partial \Omega} g \vphi \, d \mathcal{H}^{N-1},
\eeq
for every $\vphi \in H^1(\Omega)$, where 
\beq\label{g-def}
g \equiv \Phi(\nu_\Sigma) \quad \text{on } \Sigma \quad \text{ and } \quad g \equiv - \lambda \Phi(\nu_\Gamma)\quad  \text{on } \Gamma \setminus \gamma. 
\eeq
Thanks to the choice of $c_{\Omega, \Phi}$, the compatibility condition of \eqref{Neumann-problem} is satisfied. Therefore the variational solution of \eqref{Neumann-problem} exists and is Hölder continuous up to the boundary thanks to standard elliptic regularity theory (see \cite{NR2011}). 
\begin{definition}\label{viscosity-sups-def}
    We say that a lower semicontinuous function $u \colon \overline{\Omega} \rightarrow \R$ is a \textit{viscosity supersolution} of \eqref{Neumann-problem} if for every $\vphi \in C^2(\R^N)$ such that $u-\vphi $ has a local minimum at $x_0 \in \overline{\Omega}$, for $A(\cdot) = (D^2\Psi)^{-1}(\cdot)$ it holds  
    \beq\label{viscosity-sps-eqs}
    \begin{cases}
        - \div\big( A(\cdot) \nabla \vphi\big) (x_0) + c_{\Omega,\Phi} \geq 0 & x_0 \in \Omega, \\  \big(A(x_0) \nabla \vphi(x_0)\big) \cdot \nu_\Sigma(x_0) - \Phi(\nu_\Sigma(x_0)) \geq 0 & x_0 \in \Sigma \setminus \gamma, \\ \big(A(x_0) \nabla \vphi(x_0)\big) \cdot \nu_\Gamma(x_0) + \lambda \Phi(\nu_\Gamma(x_0)) \geq 0 & x_0 \in \Gamma \setminus \gamma. 
    \end{cases}
    \eeq
    If $x_0 \in \gamma$, then 
    \beq\label{viscosity-bnd-ineq}
    \max\big{\{} A(x_0) \nabla \vphi(x_0) \cdot \nu_\Sigma(x_0) - \Phi(\nu_\Sigma(x_0)), A(x_0) \nabla \vphi(x_0) \cdot \nu_\Gamma(x_0) + \lambda \Phi(\nu_\Gamma(x_0))\big{\}} \geq 0. 
    \eeq
\end{definition}
The following result shows that any variational solution of \eqref{Neumann-problem} is actually a viscosity supersolution. 

\begin{proposition}\label{var-visc-sols-prop}
     Let $\Omega$ and $\C$ be connected  and satisfy conditions \eqref{C-hyp} and \eqref{E-hyp}. Then, the variational solution of \eqref{Neumann-problem} is a viscosity supersolution in the sense of Definition \ref{viscosity-sups-def}.
\end{proposition}

\begin{proof}
      We adapt the proof of \cite[Proposition 2.2]{FJMP2026} to our setting. Under the assumptions on the regularity of $\Omega$ and $\C$, standard elliptic regularity theory ensures the existence of a variational solution $u \in H^1(\Omega)\cap C^\alpha(\overline\Omega)$, which is locally of class $C^{1,\alpha}$ up to the boundary  $\partial \Omega \setminus \gamma$, for some $\alpha \in (0,1)$. In particular, it is continuous up to the boundary and the Neumann boundary conditions are satisfied in the classical sense on $\partial \Omega \setminus \gamma$. Thus, we only have to prove the conditions on $\gamma$. 
 To this aim, let $x_0 \in \gamma$ and suppose that $\vphi \in C^2(\R^N)$ is such that $u - \vphi \geq 0$ with equality only at $x_0$. Denote $A(x) = (D^2\Psi)^{-1}(x)$ and $c = c_{\Omega,\Phi}$.

    \textbf{Step 1:} 
We prove that  at least one of the following three inequalities holds,
\beq \label{lemma-visco-eq1}
    \begin{split}
   - &\div\big( A(\cdot) \nabla \varphi\big) (x_0) + c \geq 0, \\
   &\big( A(x_0) \nabla \varphi(x_0) \big)\cdot \nu_\Sigma (x_0)- \Phi(\nu_\Sigma(x_0)) \geq 0 \qquad \text{or}\\
   &\big( A(x_0) \nabla \varphi(x_0) \big)\cdot \nu_\Gamma(x_0) + \lambda \Phi(\nu_\Gamma(x_0)) \geq 0. 
  \end{split}
    \eeq
We argue by contradiction and assume they are all negative. By continuity there exists $r>0$ such that 
\begin{eqnarray*}
& - \div\big( A\,  \nabla \varphi\big)  + c<0 \quad \text{in } \Omega \cap B_r(x_0) \quad \text{and} \\ & \big( A \,\nabla \varphi \big)\cdot \nu_\Omega - g < 0 \quad \text{on } (\pa \Omega \cap B_r(x_0)) \setminus \gamma,
\end{eqnarray*} 
where $g$ is defined in \eqref{g-def}. We define
\begin{eqnarray*}
    w \coloneqq u - \vphi, \qquad h \coloneqq \div (A \nabla \varphi ) - c\qquad \text{and} \qquad f \coloneqq A \nabla( u -\varphi ) \cdot \nu_\Omega. 
\end{eqnarray*}
Notice that $h>0$ in $\Omega \cap B_r(x_0)$ and  $f >0 $ on $\big(\pa \Omega \cap B_r(x_0)\big) \setminus \gamma$. Since $\varphi$ is regular,  $w$ is a variational solution of  
\beq
\begin{cases}
    - \div \big( A\, \nabla w) = h  & \text{in } \Omega \cap B_r(x_0), \\ A \, \nabla w \cdot \nu_\Omega = f  & \text{on } \pa \Omega \cap B_r(x_0). 
\end{cases}
\eeq
This means that for every $\psi \in H^1(\Omega)$ such that $\psi = 0$ in $\Omega \setminus B_r(x_0)$  it holds
\beq\label{01-eq}
\int_\Omega A(x) \nabla w \cdot \nabla \psi \, dx= \int_\Omega h \psi + \int_{\pa \Omega} f \psi \, d \mathcal{H}^{N-1}. 
\eeq
We choose $\psi = \min \{ w-\varepsilon,0\} \leq 0$. Notice that for $\eps$ small enough $w>\varepsilon$ in $\Omega \setminus B_r(x_0)$, so that $\psi =0$ in $\Omega \setminus B_r(x_0)$. Moreover, since $w(x_0)= 0$, then $\psi <0$ in a neighborhood of $x_0$.   
Therefore, \eqref{01-eq} with this particular choice of $\psi$ gives 
\beq\label{02-eq}
\int_{\Omega \cap B_r(x_0) \cap \{ \psi < 0\}} A(x) \nabla w \cdot \nabla w \, dx= \int_\Omega h \psi + \int_{\pa \Omega} f \psi \, d \mathcal{H}^{N-1} <0,
\eeq
where we used $\nabla \psi = \nabla w$ in $B_r(x_0) \cap \{ \psi <0\}$.
 Since $A(\cdot)$ is uniformly elliptic, the left-hand side is non-negative. This is a contradiction,  and the above claim follows. 

\textbf{Step 2:} In order to conclude we show that  \eqref{viscosity-bnd-ineq} holds, i.e., 
 \beq\label{03-eq}
  \max\{ \big( A(x_0) \, \nabla \varphi(x_0)\big) \cdot \nu_\Sigma - \Phi(\nu_\Sigma), \big( A(x_0) \, \nabla \varphi(x_0)\big)\cdot \nu_\Gamma + \lambda \Phi(\nu_\Gamma)\} \geq 0. 
    \eeq
To this aim we define the perturbation function 
\[
\theta_q (x) = \frac{1}{q^{3/2}} ( |\nabla \Psi(x)|^{-q} -1), 
\]
where $q>1$. Recalling the definition of $\Psi$ in \eqref{Psi-def}, we deduce  
\[
\nabla \Psi = (1+ d)\nabla d,
\]
which implies $|\nabla \Psi(x)| \geq1$ in $\R^N \setminus \C$. Thus, $\theta_q$ is well defined and satisfies $\theta_q \leq 0$ in $\Omega \subset \R^N \setminus \C$. Moreover, $\theta_q(x_0) = 0$, since $x_0 \in \gamma$ implies $\nabla \Psi(x_0) = \nu_\C(x_0)$. We have
\[
\nabla \theta_q (x) = - \frac{1}{\sqrt{q}} |\nabla \Psi(x)| ^{-q-2}D^2\Psi(x)  \nabla \Psi(x),
\]
which implies 
\beq\label{04-eq}
\div(\slg \theta_q) = - \frac{1}{\sqrt{q}}\div( |\nabla \Psi|^{-q-2}\nabla \Psi ). 
\eeq

We now compute $\div( |\nabla \Psi|^{-q-2}\nabla \Psi )$.  By the product rule 
\beq\label{06-eq}
\div( |\nabla \Psi|^{-q-2}\nabla \Psi ) = - (q+2) |\nabla \Psi(x) |^{-q-4} D^2\Psi \nabla \Psi  \cdot \nabla \Psi + |\nabla \Psi|^{-q-2} \div(\nabla\Psi).
\eeq
Let $\diver_\tau (\nabla \Psi)$ be the tangential divergence of $\nabla \Psi$  on $\pa\C$ and recall that (see \cite[Equation (17.23)]{Maggi2012})
\[
\diver (\nabla \Psi) = \diver_\tau (\nabla \Psi) +  D^2\Psi \nu_\C \cdot \nu_\C.
\]
Hence, equation \eqref{06-eq} becomes 
\beq
\begin{split}
    \div( |\nabla \Psi|^{-q-2}\nabla \Psi )  = &- (q+2) |\nabla \Psi(x) |^{-q-4} D^2\Psi \nabla \Psi  \cdot \nabla \Psi\\ & + |\nabla \Psi|^{-q-2} \div_\tau(\nabla\Psi)+ |\nabla \Psi|^{-q-2}  D^2\Psi \nu_\C \cdot \nu_\C. 
\end{split}
\eeq
Since $x_0 \in \partial \C$, then $\nabla \Psi(x_0) = \nu_\C(x_0)$ and $\diver_\tau (\nu_\C(x_0)) = H_{\C}(x_0)$. Therefore, the previous equality becomes 
\beq\label{05-eq}
\div( |\nabla \Psi|^{-q-2}\nabla \Psi )(x_0) =  - (q+1) D^2\Psi(x_0) \nu_\C(x_0) \cdot \nu_\C(x_0) + H_{\C}(x_0).
\eeq
The uniform convexity assumption on $\C$ yields $D^2\Psi(x_0) \nu_\C(x_0) \cdot ~\nu_\C(x_0) >0$.
Combining \eqref{04-eq} and \eqref{05-eq}, we obtain 
\beq
\div(\slg \theta_q)(x_0) = \frac{(q+1)}{\sqrt{q}} D^2\Psi(x_0) \nu_\C(x_0) \cdot \nu_\C(x_0) - \frac{1}{\sqrt{q}}H_{\C}(x_0),
\eeq
which, in turn, implies 
\beq\label{07-eq}
\lim_{q \rightarrow + \infty}\diver(\slg \theta_q)(x_0) = + \infty. 
\eeq

Let us now conclude the argument. We define the perturbed test function 
\[
\vphi_q(x)  = \vphi(x) + \theta_q(x).  
\]
By construction $\vphi_q \leq \vphi$ in $\Omega$ and $\vphi_q(x_0) = \vphi(x_0)$. Thus, $x_0$ is a local minimum point for $u- \vphi_q$. By \eqref{07-eq}, for $q>1$ large enough, it holds 
\[
- \div ( A\, \nabla  \vphi_q)(x_0) + c = - \div(\slg \theta_q)(x_0)- \div ( \slg \vphi)(x_0) + c<0.
\]
Hence, for $q$ large enough, \eqref{03-eq} holds with $\vphi_q$ in place of $\varphi$. Finally, since $\nabla \vphi_q(x_0) \rightarrow \nabla \vphi(x_0)$ as $q \to \infty$, we obtain \eqref{03-eq}. This concludes the proof. 
\end{proof}

\section{The capillary isoperimetric inequality outside convex sets}


The most important result related to our approach is the following inclusion of the  modified subdifferentials. 

\begin{lemma}\label{covering-lemma}
    Assume that  $\Omega$ and $\C$ are connected and  satisfy the conditions \eqref{C-hyp} and \eqref{E-hyp}.  Let $u$ be a variational solution of \eqref{Neumann-problem}  and let $u_\Gamma$ be its restriction to $\Gamma$. Let $T$ and $\Omega^*$ be defined as in \eqref{slope-map-def} and \eqref{supp-hyp-set-def}, respectively.  
If $\Gamma \neq \emptyset$ and $x_0 \in \Gamma$ is a minimum point of $u_\Gamma - \lambda \Phi(\nu_\C)$ on $\Gamma$, then for $n_0 = \nu_\C(x_0) $  and 
    \[
\mathbf{H}_{\lambda, n_0} \coloneqq \{ x \in \R^{N}:  x \cdot n_0 \leq   \lambda \Phi(n_0)\},
\]
it holds 
    \[
    W_\Phi \setminus \mathbf{H}_{\lambda, n_0} \subset T(\Omega^*). 
    \]
If $\Gamma = \emptyset$ then $W_\Phi  \subset T(\Omega^*)$.

\end{lemma}
\begin{proof}
We recall that by Proposition \ref{var-visc-sols-prop} $u$ is a viscosity supersolution of \eqref{Neumann-problem}. 
     Let us first consider the case when $\Gamma$ is non-empty, and let $x_0 \in \Gamma$ and $n_0$ be as in the statement of the lemma. Let us fix $v \in W_\Phi \setminus \mathbf{H}_{\lambda, n_0}$, i.e., $v \in W_\Phi$ and 
     \beq\label{00-l1-eq}
v \cdot \nu_\C(x_0) > \lambda \Phi(\nu_\C(x_0)). 
     \eeq
 Let $x_v$ be the minimum point of $y \mapsto u(y)- v \cdot \nabla \Psi(y)$ on $\overline{\Omega}$. 
   
    \textbf{Step 1:} We show that $x_v \in \Omega$. Suppose this is not the case and choose $c \in \R$ such that the function $\varphi (y) \coloneqq v \cdot \nabla \Psi(y) + c$ touches $u$ from below at $x_v$.
     
    \textbf{Case 1:} $x_v \in \Sigma \setminus \gamma$. Since $\nabla \vphi = (D^2 \Psi) v$, we have
    \beq\label{01-l1-eq}
    (D^2\Psi)^{-1}(x_v)\nabla \vphi(x_v)  \cdot \nu_\Sigma(x_v) - \Phi(\nu_\Sigma(x_v)) = v \cdot \nu_\Sigma(x_v) - \Phi(\nu_\Sigma(x_v)) < 0,
    \eeq
    where the last inequality follows from $v \in \Wulff$. This contradicts the second inequality in \eqref{viscosity-sps-eqs} and therefore $x_v \notin \Sigma \setminus \gamma$. 

    \textbf{Case 2:} $x_v \in \Gamma \setminus \gamma$. We claim that
     \beq\label{02-l1-eq}
     v \cdot \nu_\C(x_v)> \lambda \Phi(\nu_\C(x_v)). 
     \eeq
     From the minimality of $x_0$ we have 
     \[
      u(x_v) - u(x_0) \geq \lambda \Phi(\nu_\C(x_v)) - \lambda \Phi(\nu_\C(x_0)),
     \]
    which, together with the minimality of $x_v$ and \eqref{00-l1-eq}, yields
     \[
     v \cdot \nu_\C(x_v)  \geq u(x_v)-u(x_0) + v \cdot\nu_\C(x_0) >\lambda \Phi(\nu_\C(x_v)),  
     \]
      which proves \eqref{02-l1-eq}. Therefore, we have 
    \beq\label{04-l1-eq}
    (D^2\Psi)^{-1}(x_v) \nabla \vphi (x_v) \cdot \nu_\Gamma(x_v) + \lambda \Phi(\nu_\Gamma(x_v)) = - v \cdot \nu_\C(x_v) + \lambda \Phi(\nu_\C(x_v)) < 0,
    \eeq
     where we used \eqref{02-l1-eq}. This contradicts the third inequality in \eqref{viscosity-sps-eqs} and therefore $x_v \notin \Gamma \setminus \gamma$.  

    \textbf{Case 3:} $x_v\in \gamma$. In this case, \eqref{01-l1-eq} and \eqref{04-l1-eq} hold simultaneously, contradicting \eqref{viscosity-bnd-ineq}.  

    \textbf{Step 2:} We show that $v \in T(\Omega^*)$. This is straightforward from the fact that $x_v$ is a minimum point of $y \mapsto u(y) - v \cdot \nabla \Psi(y) $ on $\overline{\Omega}$ and Step 1, since
    \[
    v = (D^2\Psi)^{-1}(x_v)\nabla  u(x_v) = T(x_v). 
    \]
     Thus, the proof is completed in this case.

     If $\Gamma = \emptyset$, then by arguing as in Case 1 of Step 1 we conclude that for every $v \in \Wulff$ the minimum point of  $y \mapsto u(y)- v \cdot \nabla \Psi(y)$ is in $\Omega$. This implies $\Wulff  \subset T(\Omega^*)$. 
\end{proof}

In order to apply the arithmetic-geometric mean inequality, we need to know that at the contact points the eigenvalues of the differential of the slope map $DT$ are non-negative.  

\begin{remark}\label{jac-rem}
    Let $T$ be defined as in \eqref{slope-map-def}. Differentiating the equation $\nabla u =( D^2\Psi) T$, we obtain 
    \beq\label{det-tr-ineq}
    DT = (D^2\Psi)^{-1}(D^2u-D^3\Psi[T]). 
    \eeq
    At every point $x\in\Om^*$,
\begin{equation}\label{hesscontatto}
D^2u(x)-D^3\Psi(x)[T(x)]\geq0.
\end{equation}
Indeed, the above expression is the Hessian of the map $y\mapsto u(y)-T(x)\cdot\nabla\Psi(y)$, which has a minimum at $x$. Consequently, the eigenvalues of $DT(x)$ are real and non-negative and by the arithmetic-geometric mean inequality, we have 
\[
\det DT(x)\leq \Big(\frac{\mathrm{tr}(DT(x))}{N}\Big)^N.
\]
\end{remark}
 In what follows we will write $\mathrm{Per}$ to denote the Euclidean perimeter. We will need the following approximation result.
\begin{lemma}\label{approx-lemma}
    Let $\C \subset \R^N$ be a closed convex set with non-empty interior. Let $E \subset \R^N \setminus \C$ be a bounded set of finite perimeter. Then, there exist a sequence of smooth closed convex sets $\C_n$ and a sequence of open sets $\Omega_n \subset \R^N \setminus \C_n$, satisfying the following properties: 
    \begin{itemize}
        \item[] $\mathrm{(i)}$ $\C_n \rightarrow \C$ in the Kuratowski sense; 
        \item[] $\mathrm{(ii)}$ $\Omega_n$ and $\C_n$ satisfy the conditions \eqref{E-hyp} and \eqref{g-hyp};
        \item[] $\mathrm{(iii)}$ $|\Omega_n \triangle E| \rightarrow 0$ as $n \rightarrow \infty$ and $\partial \Omega_n \subset \{ x \, : \, \mathrm{dist}(x, \partial E) < \frac{1}{n}\}$; 
        \item[] $\mathrm{(iv)}$ $\mathrm{Per}(\Omega_n; \R^N \setminus \C_n) \rightarrow \mathrm{Per}(E; \R^N\setminus \C)$; 
        \item[] $\mathrm{(v)}$ $\H^{N-1}(\pa \Omega_n \cap \C_n) \rightarrow \H^{N-1}(\partial^*E\cap\C)$ and $\H^{N-1} \mres (\pa \Omega_n \cap \C_n) \overset{*}{\rightharpoonup} \H^{N-1}\mres(\partial^*E \cap \C)$  in the sense of measures.
    \end{itemize}
\end{lemma}

\begin{proof}
    The proof can be found  in \cite[Lemma 4.1]{FJMP2026}. We remark that the reference does not state explicitly that $\Omega_n$ and $\C_n$ satisfy condition \eqref{g-hyp}. However, this follows from the construction in  \cite[Lemma 4.1]{FJMP2026} where the approximation is given in terms of smooth functions, say $u_n$ and $g_n$, such that $\C_n = \{ x : g_n(x) \leq s\}$, $\tilde U_n = \{ x : u_n(x) < t\}$ and $\Omega_n = \tilde U_n \setminus \C_n$. The levels $s$ and $t$ are chosen such that the level sets are regular and the gradients $\nabla g_n(x)$ and $\nabla u_n(x)$ are linearly independent for all $x \in \{ g_n =s\} \cap \{ u_n= t\}$. This guarantees the condition \eqref{g-hyp}. 
\end{proof}
\begin{remark}\label{approx-rmk}
    Let $E \subset \R^N \setminus \C$ be a bounded set of finite perimeter, and let $\Omega_n$ and $\C_n$ be the sequences provided by Lemma \ref{approx-lemma}. Set $\Gamma_n \coloneqq \partial \Omega_n \cap \C_n $ for every $n \in \N$ and $\Gamma \coloneqq \partial^* E \cap \C$. Then, the statement of Lemma \ref{approx-lemma} together with Reshetnyak's Theorem (see \cite[Theorem 2.39]{AFP2000}) imply
    \[
    \Pphi(\Omega_n; \R^N \setminus \C_n) \rightarrow \Pphi(E; \R^N\setminus \C) \quad \text{and} \quad \int_{\Gamma_n} \Phi(\nu_{\Gamma_n}) \, d \H^{N-1} \rightarrow \int_\Gamma \Phi(\nu_\Gamma) \, d \H^{N-1},
    \]
    which implies
    \[
    \mathbf{J}^\Phi_{\lambda,\C_n}(\Omega_n) \rightarrow \mathbf{J}^\Phi_{\lambda, \C}(E). 
    \]
\end{remark}
We are now in the position to prove Theorem \ref{cap-theo}. 
\begin{proof}[\textbf{Proof of Theorem \ref{cap-theo}}]
    We start by showing inequality \eqref{isop-ineq} under the assumptions that $E =\Omega \subset \R^N \setminus \C$ and $\C$ are connected and  satisfy conditions \eqref{C-hyp}, \eqref{E-hyp} and \eqref{g-hyp}.  Let $u$ be a variational solution of \eqref{Neumann-problem}, which by Proposition \ref{var-visc-sols-prop} is a viscosity supersolution of \eqref{Neumann-problem}. If $\Gamma = \emptyset$ then Lemma \ref{covering-lemma} implies that  $\Wulff \subset T(\Omega^*)$, where $T$ and $\Omega^*$ are defined in \eqref{slope-map-def} and \eqref{supp-hyp-set-def}, respectively. If $\Gamma \neq \emptyset$ and 
    \[
    x_0 \in \arg \min_{x \in \Gamma} \{ u(x) - \lambda \Phi(\nu_\C(x))\}
    \]
    then by Lemma \ref{covering-lemma} we have for $\mathbf{H}_{\lambda, n_0} \coloneqq \{ x \in \R^{N}:  x \cdot n_0 \leq   \lambda \Phi(n_0)\}$ with $n_0 = \nu_\C(x_0)$ that $W_\Phi \setminus \mathbf{H}_{\lambda, n_0} \subset T(\Omega^*)$. In any case it holds 
    \[
    |W_\Phi \setminus \mathbf{H}_{\lambda, n_0}|  \leq |T(\Omega^*)|. 
    \]
     The area formula, together with Remark \ref{jac-rem} and the fact that $u$ is a viscosity supersolution of \eqref{Neumann-problem} gives 
    \beq\label{01-theo-eq}
    \begin{split}
    |W_\Phi \setminus \mathbf{H}_{\lambda, n_0}|  \leq  |T(\Omega^*)|& \leq  \int_{\Omega^*}\det (DT)\, dx \leq \int_{\Omega^*}  \Big(\frac{\mathrm{tr}(DT)}{N}\Big)^N \, dx \\ & = \int_{\Omega^*}  \Big(\frac{\diver(\slg u)}{N}\Big)^N \, dx \leq  \Big( \frac{c_{\Omega,\Phi}}{N}\Big)^N |\Omega^*|  \leq  \Big( \frac{c_{\Omega,\Phi}}{N}\Big)^N |\Omega| .
   \end{split}
    \eeq
By the definition \eqref{eq:optimal-truncation} we have  $|W_\Phi \setminus \mathbf{H}_{\lambda, n_0}| \geq \beta_{\lambda, \Phi}$, and therefore we obtain \eqref{isop-ineq}. 

Let us show that we can drop the connectedness assumption on $\Omega$. Let $\Omega = \cup_{i =1}^m \Omega_i$, where $\Omega_i$ are the connected components of $\Omega$. 
    We have 
    \[
    \mathbf{J}^\Phi_{\lambda, \C}(\Omega) = \sum_{i=1}^m \mathbf{J}^\Phi_{\lambda, \C}(\Omega_i) \geq N \beta_{\lambda, \Phi}^{1/N} \sum_{i=1}^m |\Omega_i|^{(N-1)/N} \geq  N \beta_{\lambda, \Phi}^{1/N}|\Omega|^{(N-1)/N}. 
    \]

We proceed by  removing the uniform convexity and boundedness assumptions on $\C$ and reduce to the more general case of $\C$ being only smooth, convex and closed. To this end, let $R>0$ be large enough so that $R\geq 1$ and $\Omega \subset \subset B_R$. For $\C_R \coloneqq \C \cap \overline{B}_{2R}$ we have 
\[
\mathbf{J}_{\lambda,\C}^\Phi(\Omega) = \mathbf{J}_{\lambda,\C_R}^\Phi(\Omega). 
\]
Set $d_R \coloneqq \dist(\cdot, \C_R) - \dist(\cdot,\R^N \setminus  \C_R)$. We define $d_\varepsilon \coloneqq d_R *\rho_\varepsilon$, with $\rho_\varepsilon$ a standard mollifier, and  
\[
\C_\varepsilon \coloneqq \{ x \in \R^N \, : \, d_\varepsilon (x) + \frac{\eps}{2}|x|^2\leq 3\eps R^2\}. 
\]
Then, for every $\varepsilon>0$ the set $\C_\eps$ satisfies \eqref{C-hyp} and $\C_R \subset \C_\varepsilon$. To the latter, recall that $|d_\varepsilon - d_R|< \varepsilon$ and let $x \in \C_R$. Since $d_R(x) \leq 0$, then 
\[
 d_\varepsilon(x) + \frac{\varepsilon}{2}|x|^2 \leq \eps +  2\varepsilon R^2 \leq \varepsilon R^2 + 2\varepsilon R^2 = 3\varepsilon R^2,
\]
where we used that $R \geq 1$. Similarly we see that $\C_\varepsilon \subset \{ x : d_R(x) \leq \varepsilon (3R^2 +1)\}$. Therefore we deduce that 
$\C_\varepsilon \overset{\mathcal{H}}{\longrightarrow} \C_R$ as  $\eps \rightarrow 0^+$.

Moreover, define the smooth uniformly convex function $g_\varepsilon$ as \[
g_\eps(x) = d_\varepsilon (x) + \frac{\eps}{2}|x|^2- 3\eps R^2.
\]
We may write $\C_\varepsilon = \{g_\varepsilon \leq 0\}$ and $\C_R = \{ d_R \leq 0\}$, and $d_R$ is smooth in $V_\eta :=\{-\eta < d_R <\eta\}\cap B_R$ for small $\eta$ and of course $|\nabla d_R| =1$ in $V_\eta$. It holds $g_\varepsilon \to d_R$ in $C^1_{loc}(V_\eta)$. We set $\Omega_\varepsilon = \Omega \setminus \C_\varepsilon$. By the above $C^1$-convergence and since $\Omega$ and $\C$ satisfy \eqref{g-hyp}, we deduce that also $\Omega_\varepsilon$ and $\C_\varepsilon$ satisfy \eqref{g-hyp}. The conclusion is now straightforward. Indeed, by the $C^1$-convergence $g_\varepsilon \to d_R$ and condition \eqref{g-hyp} we have 
    \[
    \mathcal{H}^{N-1}(\partial \Omega_\varepsilon \setminus \C_\eps) \rightarrow \mathcal{H}^{N-1}(\partial \Omega \setminus\C) \text{ and } \mathcal{H}^{N-1}\mres(\partial \Omega_\varepsilon \cap \C_\eps) \overset{*}{\rightharpoonup} \mathcal{H}^{N-1}\mres (\partial \Omega \cap \C)
    \]
and
\[
\mathbf{J}_{\lambda,\C_\varepsilon}^\Phi(\Omega_\varepsilon) \rightarrow \mathbf{J}_{\lambda,\C_R}^\Phi(\Omega).
\]

The more general case of $E \subset \R^N \setminus \C$ being a bounded set of finite perimeter follows by approximation thanks to Lemma \ref{approx-lemma} and Remark \ref{approx-rmk}. Finally, the case when $E$ is unbounded follows from a standard truncation argument defining $E_R = E \cap B_R$ and letting $R \to \infty$. 

Let us conclude by showing that   if  $n_0 \in \SSS^{N-1}$ is such that  $|\Wulff \setminus \mathbf{H}_{\lambda, n_0}| = \beta_{\lambda,\Phi}$, then the equality in \eqref{isop-ineq} holds for $\C = \mathbf{H}_{\lambda, n_0}$ and $E = \Wulff \setminus \mathbf{H}_{\lambda, n_0}$. This follows simply from the divergence theorem. Indeed, denote $K= \Wulff \setminus \mathbf{H}_{\lambda, n_0}$. For a.e.  $x \in \partial^* K \setminus \mathbf{H}_{\lambda, n_0}$ it holds $x \cdot \nu_K(x) = \Phi(\nu_K(x))$, while for a.e.  $x \in \partial^* K \cap \partial \mathbf{H}_{\lambda, n_0}$ it holds $x \cdot \nu_K(x) = - x \cdot n_0 = -\lambda \Phi(n_0) = -\lambda \Phi(-\nu_K(x))$. Therefore by the divergence theorem 
\[
\begin{split}
N|K| &= \int_{K} \diver(x)\, dx = \int_{\partial^* K \setminus \mathbf{H}_{\lambda, n_0}} x \cdot \nu_K(x) \, d \mathcal{H}^{N-1} + \int_{\partial^* K \cap \partial \mathbf{H}_{\lambda, n_0}} x \cdot \nu_K(x) \, d \mathcal{H}^{N-1}\\
&= \int_{\partial^* K \setminus \mathbf{H}_{\lambda, n_0}} \Phi(\nu_K(x)) \, d \mathcal{H}^{N-1} - \int_{\partial^* K \cap \partial \mathbf{H}_{\lambda, n_0}} \lambda \Phi(\nu_K(x)) \, d \mathcal{H}^{N-1} =  \mathbf{J}_{\lambda,\C}^\Phi (E). 
\end{split}
\]
This concludes the proof of the theorem.
\end{proof}

\section*{Acknowledgments}
GA and MM are members of the Gruppo Nazionale per l'Analisi Ma\-te\-ma\-ti\-ca, la Probabilit\`a e le loro Applicazioni (GNAMPA), which is part of the Istituto Nazionale di Alta Matematica (INdAM). Their work was partially supported by the GNAMPA project ``Metodi variazionali per flussi geometrici non locali e problemi isoperimetrici'', CUP E53C25002010001. GA was partially supported by the University of Ferrara. GA wishes to warmly thank the University of Jyv\"askyl\"a for its hospitality during the preparation of part of this work. VJ was partially supported by the Research Council of Finland grant 347550.  
 \bibliographystyle{siam}
\bibliography{reference}

@book {AFP2000,
    AUTHOR = {Ambrosio, Luigi and Fusco, Nicola and Pallara, Diego},
     TITLE = {Functions of bounded variation and free discontinuity
              problems},
    SERIES = {Oxford Mathematical Monographs},
 PUBLISHER = {The Clarendon Press, Oxford University Press, New York},
      YEAR = {2000},
     PAGES = {xviii+434},
      ISBN = {0-19-850245-1},
   MRCLASS = {49-02 (49J45 49K10 49Qxx)},
  MRNUMBER = {1857292},
MRREVIEWER = {J.\ E.\ Brothers},
}

@article {FJMP2026,
    AUTHOR = {Fusco, Nicola and Julin, Vesa and Morini, Massimiliano and
              Pratelli, Aldo},
     TITLE = {The {I}soperimetric {I}nequality for the {C}apillary {E}nergy
              {O}utside {C}onvex {S}ets},
   JOURNAL = {Geom. Funct. Anal.},
  FJOURNAL = {Geometric and Functional Analysis},
    VOLUME = {36},
      YEAR = {2026},
    NUMBER = {5},
     PAGES = {1457--1486},
      ISSN = {1016-443X,1420-8970},
   MRCLASS = {49 (52)},
  MRNUMBER = {5149243},
       DOI = {10.1007/s00039-026-00753-1},
       URL = {https://doi.org/10.1007/s00039-026-00753-1},
}

@book {F1986,
    AUTHOR = {Finn, Robert},
     TITLE = {Equilibrium capillary surfaces},
    SERIES = {Grundlehren der mathematischen Wissenschaften [Fundamental
              Principles of Mathematical Sciences]},
    VOLUME = {284},
 PUBLISHER = {Springer-Verlag, New York},
      YEAR = {1986},
     PAGES = {xvi+245},
      ISBN = {0-387-96174-7},
   MRCLASS = {49-02 (49F10 53-02 53A10 58E12)},
  MRNUMBER = {816345},
MRREVIEWER = {Helmut\ Kaul},
       DOI = {10.1007/978-1-4613-8584-4},
       URL = {https://doi.org/10.1007/978-1-4613-8584-4},
}

@article {C2008,
    AUTHOR = {Cabr\'e, Xavier},
     TITLE = {Elliptic {PDE}'s in probability and geometry: symmetry and
              regularity of solutions},
   JOURNAL = {Discrete Contin. Dyn. Syst.},
  FJOURNAL = {Discrete and Continuous Dynamical Systems},
    VOLUME = {20},
      YEAR = {2008},
    NUMBER = {3},
     PAGES = {425--457},
      ISSN = {1078-0947,1553-5231},
   MRCLASS = {35J60 (35B65 58J05 60F05 60G40)},
  MRNUMBER = {2373200},
MRREVIEWER = {Nicolas\ Saintier},
       DOI = {10.3934/dcds.2008.20.425},
       URL = {https://doi.org/10.3934/dcds.2008.20.425},
}

@article {LWW2023,
    AUTHOR = {Liu, Lei and Wang, Guofang and Weng, Liangjun},
     TITLE = {The relative isoperimetric inequality for minimal submanifolds
              with free boundary in the {E}uclidean space},
   JOURNAL = {J. Funct. Anal.},
  FJOURNAL = {Journal of Functional Analysis},
    VOLUME = {285},
      YEAR = {2023},
    NUMBER = {2},
     PAGES = {Paper No. 109945, 22},
      ISSN = {0022-1236,1096-0783},
   MRCLASS = {53A10 (35A23 53A07 53C40)},
  MRNUMBER = {4571870},
MRREVIEWER = {Alessandro\ Iacopetti},
       DOI = {10.1016/j.jfa.2023.109945},
       URL = {https://doi.org/10.1016/j.jfa.2023.109945},
}

@book {Maggi2012,
    AUTHOR = {Maggi, Francesco},
     TITLE = {Sets of finite perimeter and geometric variational problems},
    SERIES = {Cambridge Studies in Advanced Mathematics},
    VOLUME = {135},
      NOTE = {An introduction to geometric measure theory},
 PUBLISHER = {Cambridge University Press, Cambridge},
      YEAR = {2012},
     PAGES = {xx+454},
      ISBN = {978-1-107-02103-7},
   MRCLASS = {49-01 (26B20 28-02 49-02 49Q05 49Q20)},
  MRNUMBER = {2976521},
MRREVIEWER = {Giovanni\ Alberti},
       DOI = {10.1017/CBO9781139108133},
       URL = {https://doi.org/10.1017/CBO9781139108133},
}

@article {CGR2007,
    AUTHOR = {Choe, Jaigyoung and Ghomi, Mohammad and Ritor\'e, Manuel},
     TITLE = {The relative isoperimetric inequality outside convex domains
              in {${\bf R}^n$}},
   JOURNAL = {Calc. Var. Partial Differential Equations},
  FJOURNAL = {Calculus of Variations and Partial Differential Equations},
    VOLUME = {29},
      YEAR = {2007},
    NUMBER = {4},
     PAGES = {421--429},
      ISSN = {0944-2669,1432-0835},
   MRCLASS = {58E35 (49Q20)},
  MRNUMBER = {2329803},
MRREVIEWER = {Harish\ Seshadri},
       DOI = {10.1007/s00526-006-0027-z},
       URL = {https://doi.org/10.1007/s00526-006-0027-z},
}

@article {CGR2006,
    AUTHOR = {Choe, Jaigyoung and Ghomi, Mohammad and Ritor\'{e}, Manuel},
     TITLE = {Total positive curvature of hypersurfaces with convex
              boundary},
   JOURNAL = {J. Differential Geom.},
  FJOURNAL = {Journal of Differential Geometry},
    VOLUME = {72},
      YEAR = {2006},
    NUMBER = {1},
     PAGES = {129--147},
      ISSN = {0022-040X,1945-743X},
   MRCLASS = {53C21 (53C40)},
  MRNUMBER = {2215458},
MRREVIEWER = {Harish\ Seshadri},
       URL = {http://projecteuclid.org/euclid.jdg/1143593128},
}

@misc{CQZ2026,
      title={Sharp Planar Anisotropic Capillarity Outside Convex Obstacles and Two-Point Rigidity of Transported Boundary Images}, 
      author={Lisbeth Carrero and Alexander Quaas and Andres Zuniga},
      year={2026},
      eprint={2610.37440},
      archivePrefix={arXiv},
      primaryClass={math.AP},
      url={https://arxiv.org/abs/2610.37440}, 
      note={Preprint, arXiv:2610.37440},
}

@article {KS2025,
    AUTHOR = {Kholmatov, Shokhrukh Yu.},
     TITLE = {On the minimality of the {W}interbottom shape},
   JOURNAL = {Aequationes Math.},
  FJOURNAL = {Aequationes Mathematicae},
    VOLUME = {99},
      YEAR = {2025},
    NUMBER = {2},
     PAGES = {733--739},
      ISSN = {0001-9054,1420-8903},
   MRCLASS = {49Q20 (49J53)},
  MRNUMBER = {4897953},
MRREVIEWER = {Jacopo\ Ulivelli},
       DOI = {10.1007/s00010-024-01122-9},
       URL = {https://doi.org/10.1007/s00010-024-01122-9},
}

@article {NR2011,
    AUTHOR = {Nittka, Robin},
     TITLE = {Regularity of solutions of linear second order elliptic and
              parabolic boundary value problems on {L}ipschitz domains},
   JOURNAL = {J. Differential Equations},
  FJOURNAL = {Journal of Differential Equations},
    VOLUME = {251},
      YEAR = {2011},
    NUMBER = {4-5},
     PAGES = {860--880},
      ISSN = {0022-0396,1090-2732},
   MRCLASS = {35B65 (35J25 35K20)},
  MRNUMBER = {2812574},
MRREVIEWER = {Hongjie\ Dong},
       DOI = {10.1016/j.jde.2011.05.019},
       URL = {https://doi.org/10.1016/j.jde.2011.05.019},
}

@article {DPM2015,
    AUTHOR = {De Philippis, Guido and Maggi, Francesco},
     TITLE = {Regularity of free boundaries in anisotropic capillarity
              problems and the validity of {Y}oung's law},
   JOURNAL = {Arch. Ration. Mech. Anal.},
  FJOURNAL = {Archive for Rational Mechanics and Analysis},
    VOLUME = {216},
      YEAR = {2015},
    NUMBER = {2},
     PAGES = {473--568},
      ISSN = {0003-9527,1432-0673},
       DOI = {10.1007/s00205-014-0813-2},
       URL = {https://doi.org/10.1007/s00205-014-0813-2},
}

@article {W1967,
    AUTHOR = {Winterbottom, W. L.},
     TITLE = {Equilibrium shape of a small particle in contact with a
              foreign substrate},
   JOURNAL = {Acta Metallurgica},
    VOLUME = {15},
      YEAR = {1967},
    NUMBER = {2},
     PAGES = {303--310},
       DOI = {10.1016/0001-6160(67)90206-4},
       URL = {https://doi.org/10.1016/0001-6160(67)90206-4},
}

@article {H1951,
    AUTHOR = {Herring, Conyers},
     TITLE = {Some theorems on the free energies of crystal surfaces},
   JOURNAL = {Phys. Rev.},
  FJOURNAL = {Physical Review},
    VOLUME = {82},
      YEAR = {1951},
    NUMBER = {1},
     PAGES = {87--93},
       DOI = {10.1103/PhysRev.82.87},
       URL = {https://doi.org/10.1103/PhysRev.82.87},
}

@article {T2012,
    AUTHOR = {Thompson, Carl V.},
     TITLE = {Solid-state dewetting of thin films},
   JOURNAL = {Annu. Rev. Mater. Res.},
  FJOURNAL = {Annual Review of Materials Research},
    VOLUME = {42},
      YEAR = {2012},
     PAGES = {399--434},
       DOI = {10.1146/annurev-matsci-070511-155048},
       URL = {https://doi.org/10.1146/annurev-matsci-070511-155048},
}

@article {FM2023,
    AUTHOR = {Fusco, N. and Morini, M.},
     TITLE = {Total positive curvature and the equality case in the relative isoperimetric inequality outside convex domains},
   JOURNAL = {Calc. Var. Partial Differential Equations},
  FJOURNAL = {Calculus of Variations and Partial Differential Equations},
    VOLUME = {62},
      YEAR = {2023},
    NUMBER = {3},
     PAGES = {Paper No. 102, 32},
      ISSN = {0944-2669,1432-0835},
   MRCLASS = {49Q20 (49Q05)},
  MRNUMBER = {4550406},
MRREVIEWER = {Mattia\ Fogagnolo},
       DOI = {10.1007/s00526-023-02438-1},
       URL = {https://doi.org/10.1007/s00526-023-02438-1},
}

@misc{Tu2020,
      author = {Tu, Yucheng},
      title = {Anisotropic isoperimetric inequality outside {E}uclidean ball},
      howpublished = {Preprint, arXiv:2007.12835},
      year = {2020},
      eprint = {2007.12835},
      archivePrefix = {arXiv},
      primaryClass = {math.AP},
      url = {https://arxiv.org/abs/2007.12835},
}
\end{document}